\documentclass[11pt,reqno]{amsart}
\usepackage[letterpaper,margin=1in]{geometry}
\usepackage[T1]{fontenc}
\usepackage{lmodern,microtype,mathtools,amssymb,amsthm,enumitem,booktabs,etoolbox,tikz}
\usepackage{float}
\usepackage[hidelinks]{hyperref}
\usetikzlibrary{fit,backgrounds}
\tikzset{
 exvertex/.style={circle,fill=black,inner sep=2pt},
 invertex/.style={circle,draw=black,fill=white,line width=.65pt,inner sep=2.1pt},
 excover/.style={line width=.6pt},
 erelation/.style={line width=.65pt,dashed},
 balanced/.style={draw=red,rounded corners=5pt,line width=.65pt}
}
\hypersetup{pdftitle={A combinatorial index formula for type C Lie poset algebras of arbitrary height},pdfauthor={Vincent E. Coll, Jr.}}
\newlength{\resultpreskip}
\newlength{\resultpostskip}
\makeatletter
\def\thm@space@setup{%
 \thm@preskip=\resultpreskip
 \thm@postskip=\resultpostskip
}
\apptocmd{\th@remark}{%
 \thm@preskip=\resultpreskip
 \thm@postskip=\resultpostskip
}{}{\PackageError{index-format}{Remark spacing patch failed}{}}
\renewenvironment{proof}[1][\proofname]{\par
 \pushQED{\qed}%
 \normalfont\topsep6pt plus 2pt minus 1pt\relax
 \trivlist\@topsepadd=\resultpostskip
 \item[\hskip\labelsep\itshape #1\@addpunct{.}]\ignorespaces
}{\popQED\endtrivlist\@endpefalse}
\makeatother
\numberwithin{equation}{section}
\newtheorem{theorem}{Theorem}[section]
\newtheorem*{quotedtheorem}{Theorem}

\newtheorem{lemma}[theorem]{Lemma}
\newtheorem{corollary}[theorem]{Corollary}
\theoremstyle{definition}

\newtheoremstyle{boldexample}{\resultpreskip}{\resultpostskip}{\normalfont}{}{\bfseries}{.}{.5em}{\thmname{#1}\thmnumber{ #2}\thmnote{ (#3)}}
\theoremstyle{boldexample}
\newtheorem{example}[theorem]{Example}
\theoremstyle{remark}

\newcommand{\ind}{\operatorname{ind}}
\newcommand{\Rel}{\operatorname{Rel}}

\newcommand{\g}{\mathfrak g}

\newcommand{\calB}{\mathcal B}
\newcommand{\diag}{\operatorname{diag}}

\setlist{topsep=4pt,itemsep=3pt,parsep=0pt,leftmargin=1.8em}
\title[Type C Lie poset algebras of arbitrary height]{A combinatorial index formula for type C Lie poset algebras of arbitrary height}
\author{Vincent E. Coll, Jr.}
\date{}
\makeatletter
\renewcommand\subsection{\@startsection{subsection}{2}\z@
 {1.4\baselineskip plus .2\baselineskip minus .1\baselineskip}
 {.5\baselineskip}{\normalfont\bfseries}}
\renewcommand\subsubsection{\@startsection{subsubsection}{3}\z@
 {1.15\baselineskip plus .2\baselineskip minus .1\baselineskip}
 {.45\baselineskip}{\normalfont\bfseries}}
\let\@adminfootnotes\@empty
\def\@setauthors{%
 \begingroup\centering\footnotesize
 \vskip16pt\MakeUppercase{\authors}\par\vskip6pt
 Department of Mathematics, Lehigh University\par
 Chandler--Ullmann Hall, 17 Memorial Drive East\par
 Bethlehem, PA 18015, USA\par
 Corresponding author: \href{mailto:vec208@lehigh.edu}{vec208@lehigh.edu}\par
 ORCID: \href{https://orcid.org/0000-0002-5775-5522}{0000-0002-5775-5522}\par
 \endgroup\vskip12pt
 \begingroup\footnotesize
 \noindent\textit{2020 Mathematics Subject Classification.}\enspace\@subjclass.\par\vskip3pt
 \noindent\textit{Keywords.}\enspace\@keywords.\par
 \endgroup\vskip12pt
}
\makeatother
\begin{document}
\begin{abstract}
A Lie poset algebra is an algebra of matrices whose allowed off-diagonal entries are determined by a partially ordered set. In type C, these algebras are subalgebras of the symplectic Lie algebra \(\mathfrak{sp}_{2n}\). We give a combinatorial formula for the index of these algebras for posets of arbitrary height.
\end{abstract}
\maketitle
\pagestyle{plain}

\section{Introduction}\label{sec:intro}

A finite poset specifies a matrix pattern: label the rows and columns by its elements, and allow an off-diagonal entry at \((x,y)\) exactly when \(x<y\). In type C we use \(2n\) labels in pairs \(i,\bar i\). The map \(x\mapsto\bar x\) exchanges partners, so \(\overline{\bar x}=x\). It reverses the order: \(x<y\) exactly when \(\bar y<\bar x\). We call this map \emph{reflection}. The matrices must also preserve, to first order, a \emph{symplectic form}, a nondegenerate alternating pairing that pairs each \(i\) with \(\bar i\). The \(2n\times 2n\) matrices satisfying this symplectic condition form \(\mathfrak{sp}_{2n}\), the simple Lie algebra of type \(C_n\). The poset specifies a subalgebra of \(\mathfrak{sp}_{2n}\). The diagonal entries at \(i\) and \(\bar i\) are negatives of one another, and the entry at \((x,y)\) determines the entry at the reflected position \((\bar y,\bar x)\).

To define the \emph{index}, apply a linear functional \(F\) to the commutator of each pair of basis matrices \(X_i,X_j\). The resulting \emph{Kirillov matrix} has entries \(F([X_i,X_j])\). The index is the smallest possible dimension of its kernel as \(F\) varies. How does imposing the symplectic condition change this number?

A recent paper~\cite{height} gives a combinatorial formula for the index of type A Lie poset algebras at arbitrary height. Here we continue that study in type C. The symplectic condition adds two steps to the argument. First, we show that a functional respecting reflection can still attain the ordinary maximum rank on the strictly upper triangular part. Then we determine which diagonals occur among matrices in the kernel of a Kirillov matrix of maximum rank.

A finite poset can be represented by a graph called its \emph{Hasse diagram}. Draw an edge upward from \(x\) to \(y\) when \(x<y\) and no element lies between them. Such a comparison is called a \emph{cover}. All other comparisons can be read by following edges upward.

\begin{figure}[H]
\centering
\begin{tikzpicture}[scale=.82,every node/.style={font=\small},changed/.style={red!80!black,dashed,line width=.85pt}]
\begin{scope}[xshift=-2.3cm]
 \node[exvertex,label=below:$1$] (l1) at (0,0) {};
 \node[invertex,label={[xshift=-3pt]left:$2$}] (l2) at (-.62,.82) {};
 \node[invertex,label={[xshift=3pt]right:$3$}] (l3) at (.62,.82) {};
 \node[exvertex,label=right:$4$] (l4) at (1.40,1.52) {};
 \node[exvertex,label=left:$\bar4$] (l8) at (-1.40,.78) {};
 \node[invertex,label={[xshift=-3pt]left:$\bar3$}] (l7) at (-.62,1.48) {};
 \node[invertex,label={[xshift=3pt]right:$\bar2$}] (l6) at (.62,1.48) {};
 \node[exvertex,label=above:$\bar1$] (l5) at (0,2.3) {};
 \draw[excover] (l1)--(l2) (l1)--(l3) (l1)--(l8) (l2)--(l6) (l7)--(l5) (l6)--(l5) (l4)--(l5);
 \draw[changed] (l2)--(l7) (l3)--(l6);
 \node at (0,-.65) {\textbf{Index zero}};
\end{scope}
\begin{scope}[xshift=2.3cm]
 \node[exvertex,label=below:$1$] (r1) at (0,0) {};
 \node[invertex,label=below left:$2$] (r2) at (0,.68) {};
 \node[invertex,label={[xshift=3pt]right:$3$}] (r3) at (1.15,1.15) {};
 \node[exvertex,label=below right:$4$] (r4) at (.46,.83) {};
 \node[exvertex,label=above left:$\bar4$] (r8) at (-.46,1.47) {};
 \node[invertex,label={[xshift=-3pt]left:$\bar3$}] (r7) at (-1.15,1.15) {};
 \node[invertex,label=above right:$\bar2$] (r6) at (0,1.62) {};
 \node[exvertex,label=above:$\bar1$] (r5) at (0,2.3) {};
 \draw[excover] (r1)--(r2) (r1)--(r3) (r1)--(r7) (r2)--(r6) (r3)--(r5) (r7)--(r5) (r6)--(r5);
 \draw[changed] (r2)--(r8) (r4)--(r6);
 \node at (0,-.65) {\textbf{Index two}};
\end{scope}

\node[font=\small] at (-6.65,1.14)
 {$Q:\ \begin{array}{@{}c|@{\;}cccc@{}}
 &\bar1&\bar2&\bar3&\bar4\\\hline
 1&*&*&*&*\\ 2&*&*&{\color{red}*}&0\\ 3&*&{\color{red}*}&0&0\\ 4&*&0&0&0
 \end{array}$};
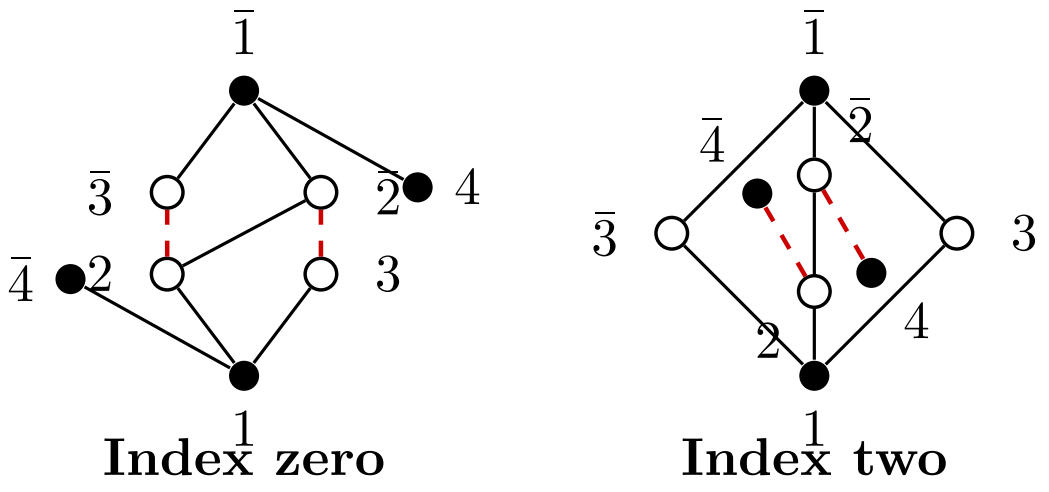
\node[font=\small] at (6.55,1.14)
 {$Q:\ \begin{array}{@{}c|@{\;}cccc@{}}
 &\bar1&\bar2&\bar3&\bar4\\\hline
 1&*&*&*&*\\ 2&*&*&0&{\color{red}*}\\ 3&*&0&0&0\\ 4&*&{\color{red}*}&0&0
 \end{array}$};
\end{tikzpicture}
\caption{Two type C posets and their symmetric matrix blocks \(Q\). The rows are \(1,\ldots,4\) and the columns are \(\bar1,\ldots,\bar4\). Asterisks mark allowed entries; red asterisks give the dashed edges.}
\label{fig:entry-swap}
\end{figure}

To see the whole matrix, list the unbarred labels first and then their partners in the same order. In this display the symplectic condition gives
\[
\renewcommand{\arraystretch}{1.1}
\begin{array}{r|cc}
 & 1,\ldots,n & \bar1,\ldots,\bar n\\\hline
 1,\ldots,n & A & Q\\
 \bar1,\ldots,\bar n & 0 & -A^{\mathsf T}
\end{array}
\qquad Q=Q^{\mathsf T}.
\]
The poset determines which entries in \(A\) and \(Q\) are allowed. The block \(A\) records comparisons between unbarred labels; \(Q\) records comparisons from an unbarred to a barred label. Figure~\ref{fig:entry-swap} compares two examples with the same \(A\), so it shows only the block \(Q\) that changes.

The two red asterisks in each matrix are reflected entries and must be equal. Their positions give the dashed edges in the diagram. Moving them leaves the strictly triangular index unchanged, with or without the symplectic condition, but changes the type C index from zero to two. Example~\ref{ex:matched-indices} gives a second pair in which even the full type A indices agree.

{\interlinepenalty=10000
The \emph{Kirillov form} is \(B_F(X,Y)=F([X,Y])\). Its kernel is the \emph{coadjoint stabilizer} of \(F\). Equivalently, \(\ind\g=\dim\g-\max_F\operatorname{rank} B_F\). A functional attaining this maximum rank is called \emph{regular}.\par}

Let \(P\) denote the poset on the \(2n\) basis labels, with \(x\mapsto\bar x\) the order-reversing involution just described. In the upper triangular matrix representation, the unbarred labels come first and the barred labels follow in reverse order. In \(P\), no barred vertex precedes an unbarred vertex. A strict relation \(x<y\) permits an entry in position \((x,y)\). The \emph{height} is the maximum number of strict steps in a chain. We return to the two examples in Figure~\ref{fig:entry-swap} in Example~\ref{ex:changed-entry}.

As in type A, let \(\g(P)\) denote the \emph{full incidence Lie algebra} and \(\g^\prec(P)\) its \emph{strictly upper triangular ideal}. Thus \(\g(P)\) contains every diagonal matrix, and both algebras permit just the off-diagonal entries determined by \(P\). Choose the symplectic form \(J\) pairing \(x\) with \(\bar x\). Following the signed matrix description of Coll, Mayers, and Russoniello~\cite{types}, the type C Lie poset algebra \(\g_C(P)\) is the fixed subalgebra of \(\g(P)\) for the Lie involution \(\tau(X)=-J^{-1}X^{\mathsf T}J\). On matrices, \(\tau\) ``reflects'' the entry at \((x,y)\) to \((\bar y,\bar x)\), with the sign determined by \(J\). In particular, a matrix fixed by \(\tau\) has opposite diagonal entries at \(i\) and \(\bar i\). The strictly upper triangular ideal of the type C algebra is denoted by \(\g_C^\prec(P)\).

Write \(\Rel(P)\) for the strict relations, and \(d_P(q)\) and \(u_P(q)\) for the numbers of strict predecessors and successors of \(q\). These counts include all comparabilities, not only covers. As in type A, \(\calB(P)\) is the family of nonempty connected \emph{balanced subsets}. A subset is balanced if each of its vertices has equally many strict predecessors and strict successors outside the subset. Connectedness is measured in the comparability graph. Reflection permutes \(\calB(P)\). Let \(B_C(P)\) count the pairs of distinct members exchanged by reflection, counting each pair once. A subset that is itself fixed contributes nothing to \(B_C(P)\). Let \(s(P)\) be the number of strict relations fixed by reflection, that is, those of the form \(x<\bar x\).

\subsection{Main result}
We first recall the index formula for the \emph{nilpotent Lie poset algebra} \(\g^\prec(P)\), before imposing the symplectic condition.

\begin{quotedtheorem}[{Coll--Mayers--Russoniello, 2020 \cite[Theorem~4]{nil}}]
For every finite poset \(P\) over a field of characteristic zero,
\[
 \ind\g^\prec(P)=\sum_{q\in P}|d_P(q)-u_P(q)|-|\Rel(P)|.
\]
\end{quotedtheorem}

Our theorem gives the type C index, first with the diagonal left out and then with it included. The second formula counts pairs of balanced sets exchanged by reflection. At height one this count reduces to the graph tests of Mayers and Russoniello~\cite{bcd}. At greater height, it can detect proper balanced subsets within a connected poset; see Example~\ref{ex:changed-entry}.

\begin{theorem}\label{thm:main}
Let \(P\) be the poset associated with a type C Lie poset algebra over an algebraically closed field of characteristic zero. Then
\[
 \ind\g_C^\prec(P)=\frac{\ind\g^\prec(P)+s(P)}{2},
 \qquad
 \ind\g_C(P)=\ind\g_C^\prec(P)-n+2B_C(P).
\]
\end{theorem}

\begin{figure}[H]
\centering
\begin{minipage}[c]{.34\textwidth}
\centering
\textbf{Hasse diagram}\par\smallskip
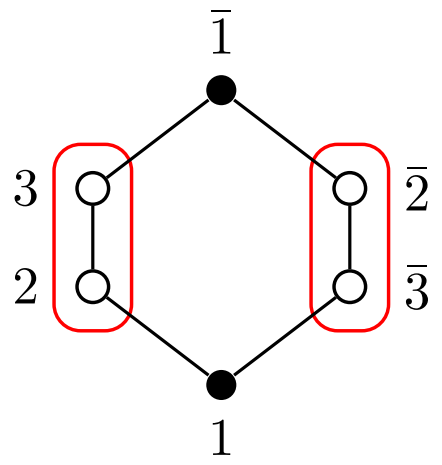
\begin{tikzpicture}[every node/.style={font=\small}]
 \node[exvertex,label=below:{$1$}] (a) at (0,0) {};
 \node[invertex,label={[xshift=-3pt]left:{$2$}}] (b) at (-.85,.65) {};
 \node[invertex,label={[xshift=-3pt]left:{$3$}}] (c) at (-.85,1.3) {};
 \node[invertex,label={[xshift=3pt]right:{$\bar3$}}] (d) at (.85,.65) {};
 \node[invertex,label={[xshift=3pt]right:{$\bar2$}}] (e) at (.85,1.3) {};
 \node[exvertex,label=above:{$\bar1$}] (f) at (0,1.95) {};
 \draw[excover] (a)--(b)--(c)--(f) (a)--(d)--(e)--(f);
 \begin{scope}[on background layer]
 \node[balanced,fit=(b)(c),inner xsep=4pt,inner ysep=5pt] {};
 \node[balanced,fit=(d)(e),inner xsep=4pt,inner ysep=5pt] {};
 \end{scope}
\end{tikzpicture}
\end{minipage}\hfill
\begin{minipage}[c]{.63\textwidth}
\centering
\textbf{Matrices in the symplectic basis}\par\smallskip\small
\[
 \begin{pmatrix} A & Q\\ 0 & -A^{\mathsf T}\end{pmatrix},\quad
 A:\ \begin{array}{@{}c|@{\;}ccc@{}} &1&2&3\\\hline
 1&h_1&*&*\\2&0&h_2&*\\3&0&0&h_3\end{array},\quad
 Q:\ \begin{array}{@{}c|@{\;}ccc@{}} &\bar1&\bar2&\bar3\\\hline
 1&a&b&c\\2&b&0&0\\3&c&0&0\end{array}.
\]
\end{minipage}
\caption{The poset of Example~\ref{ex:heightthree-contact}. The two outlined sets are balanced and are exchanged by reflection. In the block display the basis is ordered \(1,2,3,\bar1,\bar2,\bar3\) so that the symmetric block \(Q\) is displayed without reversing its columns. The letters and asterisks in \(A\) and \(Q\) are free scalars, with repeated letters denoting the same entry. The position \(1<\bar1\) is fixed by reflection and is allowed by transitivity.}
\label{fig:height3}
\end{figure}

Both examples in Figure~\ref{fig:entry-swap} have the same upper-left block:
\[
 A=\begin{pmatrix}h_1&*&*&0\\0&h_2&0&0\\0&0&h_3&0\\0&0&0&h_4\end{pmatrix}.
\]
Figure~\ref{fig:height3} shows another poset of height three and its matrix form.

In Figure~\ref{fig:height3}, reflection exchanges the two outlined subsets. They contribute one pair, and the strictly upper triangular index is two. The index formula gives \(2-3+2=1\), so Corollary~\ref{cor:contact-index-one} gives contact; see Example~\ref{ex:heightthree-contact} for the full calculation.

Section~\ref{sec:proof} proves the index formula and uses it to characterize quasi-reductivity and contact. These characterizations settle the type C case of Mayers--Russoniello~\cite[Conjecture~1]{bcd}: for algebras of index one, contact and quasi-reductivity are equivalent. Section~\ref{sec:examples} gives further examples.

\section{Proof of the index formula and applications}\label{sec:proof}

\noindent\textbf{Proof of Theorem~\ref{thm:main}.}
\pushQED{\qed}
The proof has two parts. First, in Subsection~\ref{sec:pivots}, we leave out the diagonal entries. The same matrix entry can account for several commutators, so just counting allowed entries does not give the rank. Instead, we use rectangular submatrices to show that a functional respecting reflection still attains the ordinary maximum rank. Counting the positions fixed by reflection then gives the first formula.

In Subsection~\ref{sec:diag}, we put the diagonal entries back. The rank identity tells us how the index changes once we know which diagonals occur in the kernel. Each pair of balanced sets exchanged by reflection gives one such diagonal. The main point of the second part is to show that there are no others.

\subsection{First formula: strictly upper triangular matrices}\label{sec:pivots}
We first show that the maximal rank on \(\g^\prec(P)\) is attained by a functional invariant under \(\tau\). In this section, we use \(N\) for \(\g^\prec(P)\) to shorten the matrix calculations.

\begin{lemma}\label{lem:rectangle}
Suppose all relations from a set \(L\) to a set \(U\) are present. For a generic invariant functional, the matrix \((F(E_{xy}))_{x\in L,y\in U}\) has rank \(\min(|L|,|U|)\).
\end{lemma}
\begin{proof}
For every \(x\in L\) with \(\bar x\in U\), first match \(x\) to \(\bar x\). Each of these matrix positions is fixed by the symplectic involution with sign \(+1\). Delete these matched rows and columns. A position in the remaining rectangle has its reflection outside the original rectangle: otherwise its row would have been matched. The remaining entries can therefore be set independently. Match as many of the remaining rows and columns as possible. Set the matched entries to one and the other independent entries to zero. This gives a nonzero minor of the required size.
\end{proof}

For instance, in Figure~\ref{fig:height3} take rows \(1,2\) and columns \(3,\bar1\). First use the fixed position \((1,\bar1)\); this leaves \((2,3)\) as an independent entry. The two positions give a nonzero minor.

A functional that attains the ordinary maximum rank need not respect \(\tau\). The key is to eliminate two reflected groups of rows and columns together without changing the matrix on the remaining rows and columns.

\begin{lemma}\label{lem:pivot}
The generic rank of \(B_F\) on \(N\) is unchanged when \(F\) is required to be invariant under \(\tau\).
\end{lemma}
\begin{proof}
At height at most two, the nonzero brackets in \(N\) come from paths of length two. Grouping paths by their middle vertex separates the matrix into alternating blocks with rectangular off-diagonal parts. These parts have maximal rank by Lemma~\ref{lem:rectangle}. Different blocks may use some of the same coefficients of \(F\), but all the rank conditions hold on a common nonempty open set. This proves the assertion at these heights.

Suppose the height is at least three. On a longest chain let \(p,q\) be the first and last internal vertices. All predecessors of \(p\) are minimal, and all successors of \(q\) are maximal, since otherwise the chain could be lengthened. If \(q\) has at least as many minimal predecessors as successors, take \(v=q\). Otherwise the maximal successors of \(q\), also successors of \(p\), outnumber the minimal predecessors of \(q\), and hence outnumber the predecessors of \(p\). In this case take \(v=\bar p\). In both cases \(v\) has only maximal successors and enough minimal predecessors to pair with them. Set \(w=\bar v\); its predecessors are all minimal.

Pair all units \(v\to t\) with \(t>v\) against units \(\ell\to v\) with \(\ell<v\) minimal. Pair the reflected units \(t'\to w\) with \(t'<w\) against \(w\to\ell'\) with \(\ell'>w\) maximal. The two selected rectangular pairings have full rank by Lemma~\ref{lem:rectangle}. The units \(\ell\to v\) pair only with the first outgoing group; the units \(w\to\ell'\) pair only with the second incoming group. Choose the pivot units for one group and take their reflections for the other. Even when \(w<v\), the partner units of the two groups are distinct and pair only with their respective outgoing or incoming groups. Order the chosen partners first and the outgoing and incoming units second. The matrix on these rows and columns, and its inverse, have the forms
\[
 K=\begin{pmatrix}0&M\\-M^{\mathsf T}&D\end{pmatrix},
 \qquad
 K^{-1}=\begin{pmatrix}
 M^{-\mathsf T}DM^{-1}&-M^{-\mathsf T}\\
 M^{-1}&0
 \end{pmatrix}.
\]
Here \(M\) is invertible, with one block for each of the two partner groups. An outside row has zero entries against the chosen partners. It can couple to the pivot block only in the outgoing/incoming positions, exactly where the inverse has its zero block. Consequently the Schur complement leaves the residual matrix unchanged. Any unused partner units have zero residual rows.

We now replace some relations by relations to new minimal or maximal vertices. This gives a poset to which we can apply induction. Delete all relations \(x<v\) with \(x\) internal and, by reflection, all \(w<y\) with \(y\) internal. Add reflected vertices \(w',v'\), with \(w'\) below every original successor of \(w\) and \(v'\) above every original predecessor of \(v\). Give these vertices the signs of \(w,v\), respectively. For each deleted \(x<v\) other than the possible shared relation \(w<v\), add a new minimal vertex below \(v\) and all its successors, and add the reflected maximal vertex above \(w\) and all its predecessors. If \(w<v\), the relations \(w<v'\) and \(w'<v\) replace the two incidences of that shared relation; include \(w'<v'\) in this case as well. Take the transitive closure. The new extremal vertices create no new paths between old vertices; the old retained relations are already transitive. Give only the additional minimal vertices an unbarred label and their reflected maximal partners a barred label; \(w',v'\) retain their inherited labels. If \(w'\) is barred, then \(w\) is barred, so every old successor of \(w\) is barred. Dually, if \(v'\) is unbarred, every old predecessor of \(v\) is unbarred. The new comparison \(w'<v'\) is allowed only when \(w<v\), so it cannot go from a barred to an unbarred label either. Transitive closure therefore introduces no relation from a barred label to an unbarred one.

In the new matrix, eliminate the same outgoing and incoming groups, choosing full-rank partners as before. No remaining path can have \(v\) or \(w\) as its middle vertex. For an old internal middle vertex \(x\notin\{v,w\}\), the following table records both the residual paths affected by the replacement and the corresponding bracket coefficients:
\[
\begin{array}{lll}
\text{old path}&\text{new path}&\text{old and new coefficient positions}\\ \hline
 a\to x\to b\ (a\ne w,\ b\ne v)&a\to x\to b &(a,b)\ \mapsto\ (a,b)\\
 w\to x\to b\ (b\ne v)&w'\to x\to b &(w,b)\ \mapsto\ (w',b)\\
 a\to x\to v\ (a\ne w)&a\to x\to v' &(a,v)\ \mapsto\ (a,v')\\
 w\to x\to v&w'\to x\to v' &(w,v)\ \mapsto\ (w',v')
\end{array}
\]
The last row applies only when \(w<v\); a bracket that used the shared comparison as its output uses \(w'<v'\) after the replacement. Units with no role in any residual path have zero residual rows. The extra units joining two extremal vertices contribute no rank. The table identifies the remaining rows and columns up to such zeros. Its coefficient map is injective, commutes with reflection, and preserves the involution signs because \(w'\) and \(v'\) inherit the signs of \(w\) and \(v\). Thus it preserves the generic ranks both before and after imposing invariance.

The old internal vertices remain internal: each lost predecessor \(w\) is replaced by \(w'\), and each lost successor \(v\) by \(v'\); at \(v,w\) the dummy vertices and the shared-relation replacement supply the lost incidences. Each new vertex is extremal, and no old vertex becomes internal: new predecessors or successors are added only where there were already predecessors or successors, respectively. The middle vertices of a new chain thus form an old chain that can be extended at both ends in the old poset. The height cannot increase, and no new middle sequence occurs at the original height. The chosen chain or its reflection loses a comparison between middle vertices, so either the height or the number of longest-chain middle sequences drops. Induction compares the ranks of the two residual matrices, and adding the equal pivot ranks proves the lemma.
\end{proof}

In Figure~\ref{fig:height3}, the functional taking value \(1\) only on \(E_{1,\bar1}\) is invariant. It pairs \(E_{1,x}\) with \(E_{x,\bar1}\) for each of the four internal vertices \(x\). These four disjoint pairs give rank eight, the maximal ordinary rank in this example. Reflection simply exchanges the pairs belonging to \(x\) and \(\bar x\).

Put the vertices with \(d_P(x)<u_P(x)\) in the lower set and those with \(d_P(x)>u_P(x)\) in the upper set. When the counts are equal, put \(x\) and \(\bar x\) on opposite sides. The lower set contains all predecessors of its vertices, and the upper set contains all successors of its vertices: \(d_P-u_P\) strictly increases along a comparison and changes sign under reflection. Let \(W\) be the span of the strict units internal to either side and \(C\) the span of the units from the lower to the upper side. Then \(N=W\oplus C\), \(C\) is abelian, and
\[
 \dim W=\sum_x\min(d_P(x),u_P(x)),\qquad
 \dim C-\dim W=\ind\g^\prec(P).
\]
At a regular invariant \(F\) from Lemma~\ref{lem:pivot}, the map \(W\to C^*\) induced by \(B_F\) is injective. Indeed, \(C\) is isotropic and has the maximal possible isotropic dimension, so it contains the radical; its orthogonal complement is \(C\) itself. This injection depends only on \(c=F|_C\), since \([W,C]\subseteq C\).

The involution preserves \(W,C\), and the two eigenspaces are orthogonal for \(B_F\). In \(W\), reflection exchanges the matrix positions in pairs. In \(C\), only the \(s(P)\) positions \((x,\bar x)\) are fixed, each with sign \(+1\). Writing superscript \(+\) for the fixed subspace,
\[
 \dim C^+-\dim W^+=\frac{\ind\g^\prec(P)+s(P)}2.
\]
The injection on \(W^+\), together with the abelian subspace \(C^+\), makes the rank on \(\g_C^\prec(P)\) exactly \(2\dim W^+\). This proves the first formula in Theorem~\ref{thm:main}. It also shows that, for generic invariant \(F\), the radical on \(\g_C^\prec(P)\) is contained in \(C^+\).

\enlargethispage{\baselineskip}
\subsection{Second formula: putting back the diagonals}\label{sec:diag}
We look at the diagonal entries of the matrices in the stabilizer and ignore all the other entries. The space of diagonals obtained this way is the \emph{diagonal image}.

{\interlinepenalty=10000
We first work in the full incidence algebra, before imposing the symplectic condition. Each connected balanced set gives one independent choice of diagonal in a regular stabilizer. The type A index formula tells us how many independent choices there are, so it shows that this list is complete. The new step is to show that the symplectic condition introduces no extra choices: only the differences coming from pairs exchanged by reflection remain. Write \(B(P)=|\calB(P)|\).\par}

\begin{quotedtheorem}[{Coll, 2026 \cite[Theorem~1.2, equation~(1.2)]{height}}]
For every finite poset \(P\) over a field of characteristic zero,
\[
 \ind\g(P)=\ind\g^\prec(P)-|P|+2B(P).
\]
The family \(\calB(P)\) is laminar: two members are either disjoint or one contains the other \cite[Lemma~4.3]{height}.
\end{quotedtheorem}

We now explain how the index formula gives the count and how the balanced sets supply the diagonals. We use the following dimension count in both types.

\begin{lemma}[Restoring the diagonal]\label{lem:restore-diagonal}
Let \(B\) be an alternating form on a finite-dimensional space \(V=D\oplus N\), and let \(\pi:V\to D\) be projection along \(N\). Write \(K=\ker B\), \(R=\ker(B|_{N\times N})\), and \(N^\perp=\{v\in V:B(v,N)=0\}\). If \(\pi(K)=\pi(N^\perp)\), then, with \(q=\dim\pi(K)\),
\[
 \dim K=\dim R-\dim D+2q.
\]
\end{lemma}

\begin{proof}
A vector \(d\in D\) can be adjusted by a vector of \(N\) to pair to zero with \(N\) exactly when \(B(d,R)=0\): the image of the restricted form on \(N\) consists of all functionals on \(N\) that vanish on \(R\). Thus the pairing between \(D\) and \(R\) has rank \(\dim D-q\). A vector of \(R\) lies in \(K\cap N\) exactly when it also pairs to zero with \(D\), so \(\dim(K\cap N)=\dim R-(\dim D-q)\). Adding \(\dim\pi(K)=q\) gives the formula.
\end{proof}

For an arbitrary \(F\in\g(P)^*\), both \(\ker B_F\) and
\[
 R_F=\{X\in \g(P):F([X,\g^\prec(P)])=0\}
\]
are unital associative subalgebras. For the second assertion, if \(X,Z\) are in the displayed space and \(Y\in\g^\prec(P)\), then \(F(XZY)=F(ZYX)=F(YXZ)\), using the two-sided ideal property of \(\g^\prec(P)\). The two spaces have the same diagonal image. To see this, the diagonal image of \(R_F\) is a coordinate subalgebra, spanned by indicators of the parts of a partition. Each such indicator \(e\) has an idempotent lift \(a\) in \(R_F\): apply a polynomial to a lift with diagonal \(e\), using the relatively prime powers of \(T\) and \(T-1\). The incidence unit \(ae+(1-a)(1-e)\) has diagonal \(1\) and conjugates \(e\) to \(a\). Conjugating the functional accordingly puts \(e\) in the perpendicular to \(\g^\prec(P)\), where it also commutes with every diagonal. Conjugate back to obtain the same diagonal in the full radical. This proves equality of the diagonal images.

All vertices of a connected balanced set have the same set \(L\) of predecessors outside the set and the same set \(U\) of successors outside it. Also, \(|L|=|U|\). Along any comparison inside the set, the external predecessor set increases and the external successor set decreases; balance forces both sets to be unchanged. To put its indicator in the diagonal image, consider the two rectangles \(L\to S\) and \(S\to U\). Their pairing is the external square matrix \((F(E_{\ell u}))\), repeated once per vertex of \(S\). When this matrix is invertible, unitriangular conjugations on these two rectangles can translate the two cross functionals to zero (each is shifted by multiplication with this matrix, and the matrix itself is unchanged). In those coordinates the indicator belongs to the stabilizer. Conjugating back preserves its diagonal. By Lemma~\ref{lem:restore-diagonal}, the equality of the two diagonal images gives, for generic \(F\),
\[
 \ind\g(P)=\ind\g^\prec(P)-|P|+2\dim\bigl(\diag\ker B_F\bigr).
\]
The type A index formula gives that the diagonal dimension is the number of connected balanced subsets. The indicators are independent: the sets are laminar, and each has a vertex outside all of its proper balanced subsets \cite[\S4.4]{height}. This explains the type A statement used below.

Let \(q\) be the generic diagonal dimension for \(\g_C(P)\). For invariant \(F\) the equality of diagonal images also holds on fixed subspaces by averaging. Lemma~\ref{lem:restore-diagonal}, applied to the \(n\)-dimensional space of symplectic diagonals and the strictly upper triangular ideal, now gives
\begin{equation}\label{eq:rank}
 \ind\g_C(P)=\ind \g_C^\prec(P)-n+2q.
\end{equation}

By Lemma~\ref{lem:rectangle}, the balanced-set construction above still works for generic invariant \(F\). Averaging the lifts of reflected indicators puts the independent differences \(1_S-1_{\bar S}\) in the symplectic diagonal image. Hence \(q\ge B_C(P)\).

{\interlinepenalty=10000
To rule out extra diagonals, we cannot simply take the fixed part of a generic type A stabilizer: a functional that respects \(\tau\) need not be generic among all functionals. Instead, we show that every diagonal in the generic type C stabilizer also occurs for a generic unrestricted functional.\par}

\begin{lemma}\label{lem:diag}
The generic symplectic diagonal image equals the fixed part, under \(\tau\), of the ordinary type A balanced diagonal span. In particular \(q=B_C(P)\).
\end{lemma}
\begin{proof}
Let \(L_0\) be the incidence algebra internal to the two sides of the cut; thus \(\g(P)=L_0\ltimes C\). Let \(G\) be the group of invertible incidence matrices and \(G_C=G\cap\operatorname{Sp}(J)\). The subgroup \(G_0\) of matrices block diagonal for the two sides has Lie algebra \(L_0\); its unitriangular subgroup \(U_0\) has Lie algebra \(W\). In \(G_0\cap G_C\), either block determines the other. Its unipotent subgroup \(U_0^+\) has Lie algebra \(W^+\).

The radical on the full incidence algebra is a unital associative algebra preserved by \(\tau\). Its diagonal image comes from a partition of the vertices, so there are only finitely many possibilities. The type C image is the part fixed by \(\tau\). On the open set where the radical and diagonal dimensions are constant, the diagonal image is a morphism to a Grassmannian. Its finite image therefore consists of just one subspace there. Fix a diagonal \(h\) in that generic type C image. For generic \(c\in(C^*)^+\), the stabilizer of \(c\) in \(L_0^+\) has an element with diagonal \(h\): take the internal projection of a lift from the full radical. The restrictions of generic invariant functionals contain a dense open subset of \((C^*)^+\). The projection annihilates brackets against \(C\) because \(C\) is abelian.

It is the Lie algebra of the algebraic stabilizer of \(c\) in \(G_0\cap G_C\). The semisimple part of this element is still in the stabilizer and has the same diagonal. On one cut side it can be conjugated to \(h\) by an incidence unitriangular matrix: for its \(j\)-th column take the spectral projector for the \(j\)-th diagonal eigenvalue applied to the \(j\)-th standard vector. These columns form an incidence matrix with diagonal \(1\). Reflecting the conjugation on the other side gives an element of \(U_0^+\). Write \(Z\) for the zero-weight subspace of \(C^*\) under \(h\). We have proved that
\[
 U_0^+\times Z^+\longrightarrow (C^*)^+,\qquad (u,c_0)\longmapsto u\cdot c_0
\]
is dominant. In characteristic zero its differential is surjective at a generic point. The open condition that the full action \(W\to C^*\) on \(c_0\) is injective is invariant under the internal group and holds for generic invariant \(c\), by Subsection~\ref{sec:pivots}. We may therefore choose \(c_0\in Z^+\) with that condition and with surjective differential at \((1,c_0)\); translating the group coordinate to \(1\) does not change differential rank.

For a nonzero weight \(\mu\) of \(h\), the differential in the fixed subspace is \(W_\mu^+\to(C^*)_\mu^+\). It is surjective. The full Lie action map on \(c_0\) is equivariant under \(h\) and under \(\tau\), and is injective. Since \(h\) is symplectic, reflection preserves weights. Within a weight space, every internal unit is exchanged with another, and every fixed cross position has positive sign. Consequently
\[
 \dim W_\mu^+=\dim W_\mu^-
 \ \le\ \dim (C^*)_\mu^-
 \ \le\ \dim (C^*)_\mu^+
 \ \le\ \dim W_\mu^+.
\]
All inequalities are equalities. Thus the differential also surjects onto the negative eigenspace at each nonzero weight. The zero weights are supplied by \(Z\), so the unrestricted action map \(U_0\times Z\to C^*\) is dominant.

It follows that, for a generic unrestricted \(c\), the ordinary stabilizer in \(L_0\) contains a lift of \(h\). Against \(W\) the lift's brackets can be canceled using an element of \(C\), by the surjection \(C\to W^*\) dual to the injection above (now on the ordinary generic open set). This adjustment does not affect brackets with \(C\). Thus \(h\) occurs in the diagonal image of \(R_F\) for generic unrestricted \(F\), and hence in the ordinary balanced span by equality of the diagonal images. On the diagonal, \(\tau\) reflects the entries and changes their signs. Thus each exchanged pair gives one basis vector \(1_S-1_{\bar S}\) for the fixed subspace. A set fixed by reflection gives none. This proves the reverse inclusion and the lemma.
\end{proof}
Substituting \(q=B_C(P)\) into \eqref{eq:rank} gives the second formula. This completes the proof of Theorem~\ref{thm:main}.\popQED

For example, in Figure~\ref{fig:height3} the two outlined subsets contribute one independent diagonal to the stabilizer. Its \(A\)-block has diagonal \((0,1,1)\), and its lower block has the negative diagonal. The whole poset is fixed by reflection and contributes no further diagonal.

\subsection{Quasi-reductivity and contact}\label{sec:contact}
We now apply the index formula and the count of diagonals in a regular stabilizer.
We call an algebra \emph{quasi-reductive} if it admits a functional whose stabilizer in \(G_C^\circ\), modulo the center of \(G_C^\circ\), has reductive identity component~\cite{dkt}.

\begin{theorem}[Characterization of quasi-reductivity]\label{thm:quasi-reductive}
Under the hypotheses of Theorem~\ref{thm:main}, \(\g_C(P)\) is quasi-reductive if and only if its index equals \(B_C(P)\), the number of pairs of distinct connected balanced subsets exchanged by reflection.
\end{theorem}

\begin{proof}
The matrices in a regular stabilizer with zero diagonal form a space of dimension \(\ind\g_C(P)-B_C(P)\). This is the Lie algebra of the unipotent part of the stabilizer's identity component. The algebra is solvable, and its center is diagonal: each basis matrix of the strictly upper triangular part has nonzero weight under the symplectic diagonals. The generic reductive-type criterion of Duflo, Khalgui, and Torasso \cite[Theorem~3.4.1(d)(i)]{dkt} now gives quasi-reductivity precisely when \(\ind\g_C(P)=B_C(P)\).
\end{proof}

A functional \(F\) is a \emph{contact form} if \(\ker B_F\) is a line and \(F\) is nonzero on that line.\footnote{For a contact form \(F\), the stabilizer line is spanned by the \emph{Reeb vector}, the unique vector \(R\) on that line with \(F(R)=1\).}

\begin{corollary}[{Type C case of Mayers--Russoniello~\cite[Conjecture~1]{bcd}}]\label{cor:contact-index-one}
Under the hypotheses of Theorem~\ref{thm:main}, a type \(C\) Lie poset algebra of index one is contact if and only if \(B_C(P)=1\). Equivalently, it is contact if and only if it is quasi-reductive.
\end{corollary}

\begin{proof}
Suppose the index is one. If \(B_C(P)=0\), the matrices on the radical line have zero diagonal, so the line lies in \(C^+\) by Subsection~\ref{sec:pivots}. The symplectic diagonal \(H\) with values \(1/2\) on the lower side and \(-1/2\) on the upper satisfies \([H,X]=X\) on \(C^+\). For a vector \(X\) on the radical line, \(F(X)=F([H,X])=0\). This holds on a dense open set, so there is no contact form: the contact locus, if nonempty, is open. If \(B_C(P)=1\), a nonzero matrix on the regular radical line has a nonzero diagonal. Varying the values of \(F\) on the diagonals leaves \(B_F\) unchanged, since all brackets are strictly triangular. Choose those values so that \(F\) is nonzero on the radical line. The last equivalence follows from Theorem~\ref{thm:quasi-reductive}.
\end{proof}

A Lie algebra is \emph{Frobenius} if it admits a nondegenerate Kirillov form, or equivalently if its index is zero.

\begin{corollary}\label{cor:frobenius-contact}
A type \(C\) Lie poset algebra is Frobenius exactly when its strictly upper triangular ideal has index \(n\) and there are no reflected pairs of distinct connected balanced subsets. It is contact exactly when that ideal has index \(n-1\) and there is one such pair.
\end{corollary}

\begin{proof}
The stabilizer dimension is at least its diagonal dimension, so index zero forces \(B_C(P)=0\). The index formula gives the first test. For contact, substitute \(B_C(P)=1\) and index one in the same formula.
\end{proof}

For the height-one graph tests, see \cite[Theorems~32 and~33]{bcd}. Examples~\ref{ex:heightthree-contact} and~\ref{ex:frobenius-borel} illustrate the contact and Frobenius tests, respectively.

\section{Examples}\label{sec:examples}
\begin{example}[The height-one graph test with only sum entries]
We illustrate the height-one test in the special case with only sum entries. Take four positive vertices, with no difference roots or long roots. A sum root between \(i\) and \(j\) is represented by an edge \(ij\) in an ordinary graph. The poset on the barred and unbarred labels has height one: an edge gives the two strict relations \(i<\bar j\) and \(j<\bar i\). In any connected component of a height-one poset, balance forces a set containing one vertex to contain all its neighbors. The connected balanced subsets are therefore the connected components, and reflection exchanges the two components over a connected bipartite graph. Over a connected nonbipartite graph the graph on these labels is connected.

If the graph is the path on four vertices, \(\ind\g^\prec(P)=6\), \(s(P)=0\), and \(B_C(P)=1\). The algebra has index one and is contact. If the graph is the complete graph on four vertices with one edge removed, \(\ind\g^\prec(P)=10\), \(s(P)=0\), and \(B_C(P)=0\). This algebra also has index one, but is neither contact nor quasi-reductive. Thus it is the reflected pair of balanced subsets, not the index alone, that distinguishes the examples.
\end{example}

\begin{example}[A contact example of height three]\label{ex:heightthree-contact}
Return to Figure~\ref{fig:height3}. Each vertex in either outlined pair has one predecessor and one successor outside its pair. A balanced subset containing an endpoint must contain the whole poset, and no other connected subset of internal vertices is balanced. Thus the two outlined subsets account for \(B_C(P)=1\).

There are \(11\) strict relations, and the absolute predecessor--successor differences sum to \(14\). Just one strict relation is fixed by reflection. The ordinary strictly upper triangular index is \(14-11=3\); the symplectic one is \((3+1)/2=2\). Adjoining the three-dimensional space of symplectic diagonal matrices changes the index by \(-3+2=-1\). The resulting index is one, and the algebra is contact by Corollary~\ref{cor:frobenius-contact}.

We can also exhibit a contact form directly. In the block display of Figure~\ref{fig:height3}, take the functional that adds the entries \(A_{23}\), \(Q_{11}\), and \(A_{22}\). The basis matrices for \(A_{12}\) and \(Q_{12}\) pair under its Kirillov form, as do those for \(A_{13}\) and \(Q_{13}\). The two remaining basis matrices of the strictly upper triangular part, those for \(A_{23}\) and \(Q_{11}\), pair independently with the diagonal through \(h_2-h_3\) and \(2h_1\). The form therefore has rank \(8\). Its kernel is the line with \(h_1=0\), \(h_2=h_3\), and all off-diagonal entries zero. The functional takes the value \(1\) at the diagonal with \(h_2=h_3=1\).
\end{example}

\begin{example}[The symplectic Borel is Frobenius]\label{ex:frobenius-borel}
For the Borel subalgebra of \(\mathfrak{sp}_{2n}\) consisting of upper triangular matrices, the poset is the chain on \(2n\) vertices. Its connected balanced subsets are the centered intervals, all fixed by reflection. Hence \(B_C(P)=0\). Since \(\ind\g^\prec(P)=s(P)=n\), the strictly upper triangular index is \(n\). Thus the Borel is Frobenius by Corollary~\ref{cor:frobenius-contact}.
\end{example}

\begin{example}[One changed matrix entry changes the index]\label{ex:changed-entry}
Figure~\ref{fig:entry-swap} compares two twelve-dimensional subalgebras of \(\mathfrak{sp}_{8}\).
The common block \(A\) is displayed in Section~\ref{sec:intro}. In the two blocks \(Q\) shown in Figure~\ref{fig:entry-swap}, the only change is from positions \((2,3)\) and \((3,2)\) to positions \((2,4)\) and \((4,2)\).

The two posets in Figure~\ref{fig:entry-swap} have height three, with \(14\) strict relations and a sum of \(20\) for the absolute predecessor--successor differences. Two relations are fixed by reflection in each, so both symplectic strictly upper triangular ideals have index \((20-14+2)/2=4\).

See Figure~\ref{fig:entry-swap-balanced} for the same two posets with the balanced subsets outlined. Reflection fixes the outlined subset on the left and exchanges the two on the right.

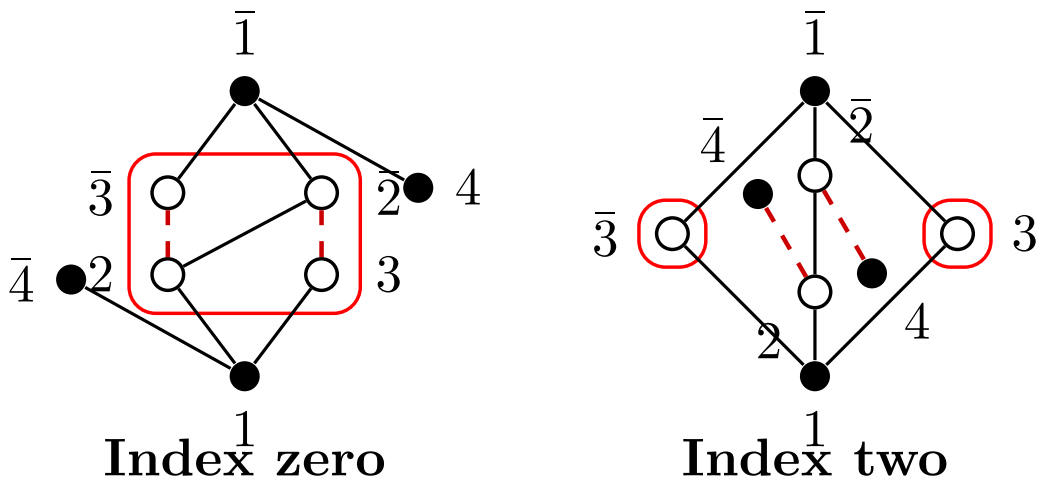
\begin{figure}[H]
\centering
\begin{tikzpicture}[scale=.82,every node/.style={font=\small},changed/.style={red!80!black,dashed,line width=.85pt}]
\begin{scope}[xshift=-2.3cm]
 \node[exvertex,label=below:$1$] (l1) at (0,0) {};
 \node[invertex,label={[xshift=-3pt]left:$2$}] (l2) at (-.62,.82) {};
 \node[invertex,label={[xshift=3pt]right:$3$}] (l3) at (.62,.82) {};
 \node[exvertex,label=right:$4$] (l4) at (1.40,1.52) {};
 \node[exvertex,label=left:$\bar4$] (l8) at (-1.40,.78) {};
 \node[invertex,label={[xshift=-3pt]left:$\bar3$}] (l7) at (-.62,1.48) {};
 \node[invertex,label={[xshift=3pt]right:$\bar2$}] (l6) at (.62,1.48) {};
 \node[exvertex,label=above:$\bar1$] (l5) at (0,2.3) {};
 \draw[excover] (l1)--(l2) (l1)--(l3) (l1)--(l8) (l2)--(l6) (l7)--(l5) (l6)--(l5) (l4)--(l5);
 \draw[changed] (l2)--(l7) (l3)--(l6);
 \begin{scope}[on background layer]
  \node[balanced,fit=(l2)(l3)(l7)(l6),inner xsep=4pt,inner ysep=4pt] {};
 \end{scope}
 \node at (0,-.65) {\textbf{Index zero}};
\end{scope}
\begin{scope}[xshift=2.3cm]
 \node[exvertex,label=below:$1$] (r1) at (0,0) {};
 \node[invertex,label=below left:$2$] (r2) at (0,.68) {};
 \node[invertex,label={[xshift=3pt]right:$3$}] (r3) at (1.15,1.15) {};
 \node[exvertex,label=below right:$4$] (r4) at (.46,.83) {};
 \node[exvertex,label=above left:$\bar4$] (r8) at (-.46,1.47) {};
 \node[invertex,label={[xshift=-3pt]left:$\bar3$}] (r7) at (-1.15,1.15) {};
 \node[invertex,label=above right:$\bar2$] (r6) at (0,1.62) {};
 \node[exvertex,label=above:$\bar1$] (r5) at (0,2.3) {};
 \draw[excover] (r1)--(r2) (r1)--(r3) (r1)--(r7) (r2)--(r6) (r3)--(r5) (r7)--(r5) (r6)--(r5);
 \draw[changed] (r2)--(r8) (r4)--(r6);
 \begin{scope}[on background layer]
  \node[balanced,fit=(r3),inner sep=3pt] {};
  \node[balanced,fit=(r7),inner sep=3pt] {};
 \end{scope}
 \node at (0,-.65) {\textbf{Index two}};
\end{scope}

\end{tikzpicture}
\caption{The posets from Figure~\ref{fig:entry-swap} revisited. The outlines mark \(\{2,3,\bar3,\bar2\}\) on the left and \(\{3\}\), \(\{\bar3\}\) on the right. Only the two subsets on the right are exchanged by reflection.}
\label{fig:entry-swap-balanced}
\end{figure}

{\interlinepenalty=10000
The difference is in the balanced subsets. In the following counts the whole poset contributes a reflection-fixed set in both examples. A balanced subset containing any extremal vertex must contain all vertices comparable to it; in either diagram this first forces \(1\) or \(\bar1\) and then the whole poset. On the left, each internal vertex has just \(1\) and \(\bar1\) outside the four-vertex outline as predecessor and successor. The internal order has height one and is connected, so balance forces the whole outline. It contributes no pair to \(B_C(P)\). On the right, \(2\) has two extremal successors but only one predecessor, so it cannot belong to a proper balanced subset; the same holds by reflection for \(\bar2\). The two remaining internal vertices give the balanced singletons \(3\) and \(\bar3\). These contribute one pair. Thus the full indices are \(4-4=0\) on the left and \(4-4+2=2\) on the right.\par}
\end{example}

\begin{example}[Equal type A indices, different type C indices]\label{ex:matched-indices}
Use five unbarred labels and their partners. In both examples the only allowed off-diagonal entries of \(A\) are \(A_{12}\) and \(A_{13}\). The symmetric blocks are
\[
 Q_{\mathrm{left}}=
 \begin{pmatrix}
 *&*&*&*&*\\ *&*&0&0&0\\ *&0&*&0&0\\ *&0&0&0&*\\ *&0&0&*&0
 \end{pmatrix},
 \qquad
 Q_{\mathrm{right}}=
 \begin{pmatrix}
 *&*&*&*&*\\ *&*&0&*&0\\ *&0&0&0&0\\ *&*&0&*&0\\ *&0&0&0&0
 \end{pmatrix}.
\]
Rows are indexed by \(1,\ldots,5\) and columns by \(\bar1,\ldots,\bar5\), as in Figure~\ref{fig:entry-swap}. Both posets have height three and \(17\) strict relations. In each, the sum of absolute predecessor--successor differences is \(26\), and three strict relations are fixed by reflection.

On the left the proper connected balanced subsets are \(\{2,\bar2\}\) and \(\{3,\bar3\}\), both fixed. On the right they are \(\{3\}\) and \(\{\bar3\}\), which are exchanged. The whole poset is also connected and balanced in both cases. Thus both ordinary strictly upper triangular indices are \(26-17=9\), both full incidence indices are \(9-10+2\cdot3=5\), and both strictly upper triangular type C indices are \((9+3)/2=6\). But the full type C index is \(6-5=1\) on the left and \(6-5+2=3\) on the right. Even with the same ordinary indices and the same number of fixed strict relations, the action of reflection on balanced subsets changes the answer.
\end{example}

\section*{Declarations}

\noindent\textbf{Funding.} This research received no specific funding.

\noindent\textbf{Declaration of competing interest.} The author declares no competing interests.

\noindent\textbf{Data availability.} No external datasets were used. The examples are specified in the article.

\end{document}